\documentclass[11pt]{amsart}
\usepackage{amsmath}
\usepackage{amssymb}
\usepackage{amsfonts}
\usepackage{amsthm}
\usepackage{enumerate}
\usepackage[mathscr]{eucal}
\usepackage{graphicx}
\usepackage[bookmarksnumbered, bookmarksopen, colorlinks, citecolor=blue, linkcolor=blue]{hyperref}

\allowdisplaybreaks

\newtheorem{theorem}{Theorem}[section]
\newtheorem{lemma}[theorem]{Lemma}
\newtheorem{corollary}[theorem]{Corollary}

\theoremstyle{definition}

\newtheorem{prop}[theorem]{Proposition}

\theoremstyle{remark}

\numberwithin{equation}{section}

\hypersetup{
  pdftitle={Failure of weak type (1,1) for singular integrals with spherical Hardy space kernels},
  pdfauthor={Xudong Lai and He Mi},
  pdfsubject={Homogeneous singular integrals, maximal truncations and divergence of principal values},
  pdfkeywords={spherical Hardy space, rough singular integral, weak type (1,1), maximal truncation}}
\newcommand{\Sphere}{S^{n-1}}
\newcommand{\Hzero}{H^1_0(\Sphere)}
\newcommand{\WT}{\mathcal W}
\newcommand{\weak}[1]{\lVert #1\rVert_{1,\infty}}
\newcommand{\E}{\mathbb E}
\newcommand{\Prob}{\mathbb P}
\newcommand{\1}{\mathbf 1}
\newcommand{\Dir}{\mathcal D}
\newcommand{\meas}{\mathfrak m}
\newcommand{\proj}{\mathsf P}
\newcommand{\even}{\mathrm e}
\newcommand{\odd}{\mathrm o}
\newcommand{\ii}{\mathrm i}
\newcommand{\dd}{\mathop{}\!\mathrm{d}}
\newcommand{\eps}{\varepsilon}
\newcommand{\R}{\mathbb R}
\newcommand{\Z}{\mathbb Z}
\newcommand{\T}{\mathbb T}
\newcommand{\ev}[1]{\mathbf e_{#1}}
\DeclareMathOperator{\supp}{supp}
\DeclareMathOperator{\diam}{diam}
\DeclareMathOperator{\dist}{dist}
\DeclareMathOperator{\sgn}{sgn}
\begin{document}

\title[Singular integrals with spherical Hardy space kernels]
{Failure of weak type $(1,1)$ for singular integrals with spherical Hardy space kernels}

\author{Xudong Lai}
\address{Xudong Lai: Institute for Advanced Study in Mathematics, Harbin Institute of Technology, Harbin, 150001, People's Republic of China}
\email{xudonglai@hit.edu.cn}
\author{He Mi}
\address{He Mi: Institute for Advanced Study in Mathematics, Harbin Institute of Technology, Harbin, 150001, People's Republic of China}
\email{18736903576@163.com}

\begin{abstract}
For each $n\ge2$ we construct a real, mean-zero angular function in
the Coifman--Weiss Hardy space on $S^{n-1}$, supported in an
arbitrarily small cap, for which the homogeneous singular integral
and its maximal truncation both fail to be of weak type $(1,1)$.
Both estimates fail for every nonzero real linear combination of
this function and its antipodal reflection, including its even and
odd parts. For each such kernel we find a nonnegative $L^1$ function
whose truncated integrals tend to infinity in absolute value almost
everywhere along a sequence of dyadic radii independent of the point.
Given $M>0$ and $\varepsilon>0$, we construct a smooth nonnegative
test of unit mass for which the principal value and all sufficiently
small truncations exceed $M$ in absolute value on a common subset
of the unit cube of measure greater than $1-\varepsilon$.
For $N=2^m$ we choose $N$ rescalings of a single smooth profile so
that the even and odd parts of their average each give a weak type
constant of at least $c_n\sqrt{\log N}$.
We also obtain an odd counterexample in $L^1(S^{n-1})$ outside
$H^1(S^{n-1})$ with separated positive and negative supports.
\end{abstract}
\maketitle

\section{Introduction and main results}\label{sec:intro}

Let $n\ge2$ and let $\sigma$ be surface measure on $\Sphere$.
Given $\Omega\in L^1(\Sphere)$ with $\int_{\Sphere}\Omega\,\dd\sigma=0$,
write $\widehat y=y/|y|$ for $y\ne0$ and set
\begin{equation}\label{eq:trunc}
 T_{\Omega,R}f(x)=\int_{|y|>R}
       \frac{\Omega(\widehat y)}{|y|^n}f(x-y)\,\dd y,\qquad R>0.
\end{equation}
We consider the principal value and the maximal truncation
\[
 T_\Omega f(x)=\lim_{R\downarrow0}T_{\Omega,R}f(x),\qquad
 T_\Omega^*f(x)=\sup_{R>0}|T_{\Omega,R}f(x)|.
\]
The truncation is Euclidean, with the same radius in all directions.
We first take $f\in C_c^\infty(\R^n)$, so that the principal value
exists everywhere.

Under the assumption $\Omega\in L\log L(\Sphere)$, Seeger
\cite{Seeger} proved weak type $(1,1)$ for $T_\Omega$ and Lai
\cite{Lai} for $T_\Omega^*$. Here $L\log L$ means that
$\int_{\Sphere}|\Omega|\log(\mathrm e+|\Omega|)\,\dd\sigma<\infty$. See also Bhojak and Shrivastava
\cite{BS} for jump and variation estimates.
Does the assumption $\Omega\in H^1(\Sphere)$ together with mean zero
suffice for either weak type $(1,1)$ estimate? We answer both
questions in the negative. These questions appear in Table~2 of
Grafakos and Stefanov \cite{GS}. Table~3 asks the corresponding
questions for odd integrable kernels.

We use the atomic description of the Coifman--Weiss space \cite{CW}.
A real atom $a$ is supported in a geodesic ball $B$ in $\Sphere$,
satisfies $\int a\,\dd\sigma=0$, and has
$\|a\|_\infty\le \sigma(B)^{-1}$. We allow $B=\Sphere$.
We denote the mean-zero subspace by $\Hzero$ and use the norm
\[
 \|\Omega\|_{H^1}
   =\inf\left\{\sum_j|c_j|:\ \Omega=\sum_j c_j a_j,\quad
                  a_j\ \text{atoms}\right\}.
\]
The sums converge in $L^1$. Allowing an additional constant atom
does not change this norm on the mean-zero subspace, since the
constant terms then sum to zero.

In dimension two Stefanov \cite[Theorem~1]{Stefanov} obtained a
weak type $(1,1)$ bound $C\sum_\nu |c_\nu|$ for $T_\Omega$ when
$\Omega=\sum_\nu c_\nu a_\nu$ is a finite sum of atoms at one scale.
The atoms are bounded by $2^l$, their supporting arcs have lengths
comparable to $2^{-l}$ and any two overlap in at most half the
length of the shorter arc. The constant is independent of $l$ and
the number of atoms. Our atoms have widely separated scales.
Under weaker Orlicz size assumptions, Bhojak \cite[Theorem~2]{Bhojak}
constructed kernels for which $p=2$ is the only exponent in
$(1,\infty)$ giving $L^p$ boundedness of $T_\Omega$. For mean-zero spherical Hardy kernels
both operators are bounded on $L^p$ for all $1<p<\infty$ \cite{GS}.

For a measurable function $g$ put
$\weak{g}=\sup_{\lambda>0}\lambda|\{x:|g(x)|>\lambda\}|$.
We restrict the tests to nonnegative smooth functions of compact support and put
\begin{equation}\label{eq:weak}
 \WT(\Omega)=
 \sup_{\substack{0\le f\in C_c^\infty(\R^n)\\ f\ne0}}
       \frac{\weak{T_\Omega f}}{\|f\|_1}.
\end{equation}
Write $J\Omega(\theta)=\Omega(-\theta)$ and set
$\Omega_{\even}=(\Omega+J\Omega)/2$ and
$\Omega_{\odd}=(\Omega-J\Omega)/2$.

\begin{theorem}\label{thm:main}
Let $v\in\Sphere$ and let $V$ be any open cap centered at $v$.
There is a real $\Phi\in\Hzero$ such that
\begin{gather*}
 \|\Phi\|_1=1,\qquad \|\Phi\|_{H^1}\le C_n,\qquad
 \Phi\notin L\log L(\Sphere),\\
 \supp\Phi\Subset V,\qquad
 \supp\Phi\cap\supp J\Phi=\varnothing,\qquad
 \Phi\in C^\infty(\Sphere\setminus\{v\}).
\end{gather*}
For every $(\alpha,\beta)\in\R^2\setminus\{(0,0)\}$, let
$\Omega=\alpha\Phi+\beta J\Phi$. Then the following assertions hold.
\begin{enumerate}[(i)]
\item $\WT(\Omega)=\infty$. Both $T_\Omega$ and $T_\Omega^*$ fail
      to be of weak type $(1,1)$.
\item For each integer $j\ge1$ there exist a nonnegative function
      $f_j\in C_c^\infty(\R^n)$ supported in $[-3,3]^n$ with
      $\|f_j\|_1=1$, a dyadic number $0<\rho_j\le2^{-j}$ and a
      Borel set $E_j\subset[0,1]^n$ with $|E_j|>1-2^{-j}$ such that
      \[
       |T_\Omega f_j(x)|>2^j,\qquad |T_{\Omega,R}f_j(x)|>2^j
           \quad(x\in E_j,\ 0<R\le\rho_j).
      \]
\item There exist a nonnegative function $f\in L^1(\R^n)$ and a
      sequence $r_j\in 2^\Z$ decreasing to zero such that
      \begin{equation}\label{eq:div}
       |T_{\Omega,r_j}f(x)|\longrightarrow\infty
             \quad\text{for almost every }x\in\R^n.
      \end{equation}
\end{enumerate}
\end{theorem}

The same $\Phi$ works for all $\alpha,\beta$ as above, in particular
for the choices giving its even and odd parts. In (i) no
finite weak type constant exists, even if it may depend on $\Omega$.
In particular, the principal value on smooth tests has no weak type
$(1,1)$ extension to $L^1$. The inputs and radii in (ii) and (iii)
may depend on $\Omega$. In (iii) the sequence is independent of $x$.
For almost every $x$, the principal value for this $f$ fails to exist
as a finite number and $T_\Omega^*f(x)=\infty$.

The following quantitative estimate is the main step of the proof.
The profile defining $A_\delta$ is given in \eqref{eq:profile} below.
All constants denoted by $c_n,C_n$ are positive, depend only on $n$
once the profile is fixed, and may change from line to line.

\begin{theorem}\label{thm:finite}
For each $n\ge2$ there is a family of real smooth functions
$A_\delta$, $0<\delta\le1$, with $\|A_\delta\|_1=1$ and
$A_\delta/C_n$ an atom, with the following property. Given an integer
$m\ge1$, $N=2^m$, $a>0$ and $L>1$, one can choose
$0<\delta_N<\cdots<\delta_1<\min(a,1)$ with
$\delta_\ell/\delta_{\ell+1}>L$ and pairwise disjoint supports
of the $A_{\delta_\ell}$, so that
\begin{equation}\label{eq:finite}
 W=\frac1N\sum_{\ell=1}^N A_{\delta_\ell},\qquad
 \min\{\WT(W_{\even}),\WT(W_{\odd})\}\ge c_n\sqrt m .
\end{equation}
The same scales work for both parities. The test functions may differ.
\end{theorem}

On $C_c^\infty(\R^n)$ we have $|T_\Omega f|\le\sup_{k\ge1}|T_{\Omega,2^{-k}}f|$.
Thus \eqref{eq:finite} holds for maximal truncations even with this
restriction on the radii. The $H^1$ norms of $W$ and both its
projections are bounded by $C_n$ independently of $m$.

The proof starts with a finite product of two-point spaces.
We put two integer thresholds on each coordinate. Switching the threshold of a
coordinate can change the coefficient of its own difference without
changing the sets of coordinates retained by any later difference. In Section~\ref{sec:square}
we use this freedom to obtain a square function of size $\sqrt m$ in
weak $L^1$. Section~\ref{sec:tor} realizes signed sums of the differences
by pairs of torus multipliers. In Section~\ref{sec:euclid} we choose
Euclidean frequencies so that the leading power of a large parameter
decides whether an angular integral vanishes in the limit.
Sections~\ref{sec:fixed} and~\ref{sec:div} give a single angular
function and prove the truncation results. Section~\ref{sec:separation}
treats odd kernels with separated positive and negative supports.

\section{Preliminaries}\label{sec:pre}

\subsection{Truncations}
Put $Q_A=[-A,A]^n$ and $Q=Q_1$. If $\Psi\in L^1(\Sphere)$,
$f\in L^1(\R^n)$ and $A,R>0$, Tonelli's theorem gives
\begin{equation}\label{eq:local}
\begin{aligned}
 &\int_{Q_A}\int_{|y|>R}\frac{|\Psi(\widehat y)|}{|y|^n}
                                    |f(x-y)|\,\dd y\,\dd x\\
 &=\int_{\Sphere}|\Psi(\theta)|\int_{\R^n}|f(u)|
       \int_R^\infty \1_{Q_A}(u+t\theta)\frac{\dd t}{t}\,\dd u\,\dd\sigma(\theta)\\
 &\le \frac{2\sqrt n A}{R}\|\Psi\|_1\|f\|_1 .
\end{aligned}
\end{equation}
Indeed, a line meets $Q_A$ in a set of length at most $2\sqrt n A$.
Taking $A$ and $1/R$ to be positive integers gives a common set of
full measure on which the integrals converge absolutely for every
$R>0$ and depend continuously on $R$. Hence the supremum in $T_\Psi^*$
can be taken over positive rational radii.

If $\int\Psi\,\dd\sigma=0$ and $f\in C_c^\infty(\R^n)$, set
\[
 L_f=\|\nabla f\|_\infty+\diam(\supp f)\|f\|_\infty,\qquad L_0=0.
\]
Writing $T_{\Psi,0}=T_\Psi$, we have
\begin{equation}\label{eq:stable}
\begin{aligned}
 \sup_{R\ge0}\|T_{\Psi,R}f\|_\infty&\le L_f\|\Psi\|_1,\\
 \|T_{\Psi,R}f-T_\Psi f\|_\infty&\le R\|\nabla f\|_\infty\|\Psi\|_1.
\end{aligned}
\end{equation}
For the second estimate subtract $f(x)$ on each sphere and integrate
$|f(x-t\theta)-f(x)|\le t\|\nabla f\|_\infty$ against $\dd t/t$ up to
$R$. This also gives existence of the principal value and the first
estimate for the part with $t\le1$. For $t\ge1$, use $1/t\le1$ and
bound the length of the set of contributing $t$ by $\diam(\supp f)$.
For fixed $R>0$ the truncation is continuous in $x$ by dominated
convergence on compact sets. The second estimate gives the same
conclusion for $T_\Psi f$.

\subsection{A single angular profile}
Let $\ev1,\ldots,\ev n$ be the standard basis of $\R^n$.
Fix two nonnegative functions $\rho_+,\rho_-\in C_c^\infty(\R^{n-1})$
of integral one with
\[
\begin{aligned}
 \supp\rho_+&\subset\{u:|u|<3,\ 1<u_1<5/4\},\\
 \supp\rho_-&\subset\{u:|u|<3,\ -5/2<u_1<-9/4\}.
\end{aligned}
\]
Set $\rho=(\rho_+-\rho_-)/2$. The two supports are disjoint, and
\begin{equation}\label{eq:mom}
\begin{gathered}
 \int\rho=0,\qquad \int|\rho|=\int\rho(u)\sgn(u_1)\,\dd u=1,\\
 \gamma_{\even}:=-\int\rho(u)\log|u_1|\,\dd u
        \ge\tfrac12\log(9/5),\qquad \gamma_{\odd}:=\pi/2 .
\end{gathered}
\end{equation}
For $0<\delta\le1$ define $A_\delta$ by
\begin{equation}\label{eq:profile}
 \Theta_\delta(u)=\frac{(\delta u,1)}{\sqrt{1+\delta^2|u|^2}},\qquad
 \int_{\Sphere}g A_\delta\,\dd\sigma
       =\int_{\R^{n-1}}g(\Theta_\delta(u))\rho(u)\,\dd u
\end{equation}
for continuous $g$. Write $D_u=1+\delta^2|u|^2$. The Gram matrix of
the differential is $\delta^2D_u^{-1}(I-\delta^2uu^{\mathsf T}/D_u)$.
The matrix in parentheses has determinant $D_u^{-1}$. Consequently
\[
 \dd\sigma(\Theta_\delta(u))=\delta^{n-1}D_u^{-n/2}\,\dd u,\qquad
 A_\delta(\Theta_\delta(u))=\delta^{1-n}D_u^{n/2}\rho(u).
\]
The parametrization is injective. Thus $A_\delta$ has mean zero
and $L^1$ norm one. It extends smoothly by zero and its support lies in
\begin{equation}\label{eq:ring}
 \{\theta:\arctan\delta<\dist(\theta,\ev n)<\arctan(3\delta)\}.
\end{equation}
The sup norm is bounded by $10^{n/2}\|\rho\|_\infty\delta^{1-n}$.
The cap of radius $\arctan(3\delta)$ has measure at most
$|S^{n-2}|(3\delta)^{n-1}/(n-1)$ by polar coordinates, with $|S^0|=2$.
This proves the atom bound in Theorem~\ref{thm:finite}. A simultaneous
rotation of the angular function and the test function preserves
\eqref{eq:weak}.

\subsection{Averaging over phases}
Fix $0\le\chi\le1$ in $C_c^\infty(\R^n)$ equal to one on $Q_2$
and supported in $Q_3$. Let $\meas$ be Haar probability measure on
$\T^\nu$, where $\T=\R/\Z$. Given vectors $\zeta_j\in\R^n$ and a
nonnegative trigonometric polynomial $P$ of integral one, put
\begin{equation}\label{eq:phase}
\begin{aligned}
 Z(x)&=(\zeta_j\cdot x\bmod 1)_{j=1}^\nu,\qquad
 \zeta(k)=\sum_{j=1}^\nu k_j\zeta_j,\\
 f_z(x)&=\chi(x)P(z+Z(x)),\qquad z\in\T^\nu .
\end{aligned}
\end{equation}
Suppose $\Psi$ is an integrable mean-zero angular function and
$\meas\{z:|T_\Psi f_z(x)|>\lambda\}\ge p>0$ for each $x\in Q$,
where $\lambda>0$. Then some $z$ satisfies $f_z\ne0$ and
\begin{equation}\label{eq:phasebound}
 \frac{\weak{T_\Psi f_z}}{\|f_z\|_1}
      \ge\frac{\lambda p|Q|}{2\int_{\R^n}\chi}.
\end{equation}
Indeed, the measure of the superlevel set in $Q$ has average at least
$p|Q|$ over $z$, while the average of $\|f_z\|_1$ equals $\int\chi$.
Both quantities vanish if $f_z=0$. Comparing the two integrals proves
\eqref{eq:phasebound}. Joint measurability follows from the finite
Fourier expansion and \eqref{eq:stable}. In particular, we need no
independence assumption on the frequencies $\zeta_j$.

\section{Two thresholds and a square function}\label{sec:square}

\subsection{The finite model}
Let $\Dir$ be a nonempty finite set of integers, which we call
directions. Give them positive weights $w_d$ with $\sum_d w_d=1$.
On the product space of independent symmetric signs $r_1,\ldots,r_\nu$,
let $P_I$ denote conditional expectation given $(r_h)_{h\in I}$.
Choose integers
\[
 a_1<\cdots<a_\nu,\qquad b_j^1\le b_j^0\quad(1\le j\le\nu)
\]
subject to the condition
\begin{equation}\label{eq:agree}
 \1_{\{b_h^1\le a_j-d\}}=\1_{\{b_h^0\le a_j-d\}}
                 \quad(d\in\Dir,\ h<j).
\end{equation}
Define
\begin{equation}\label{eq:square}
\begin{aligned}
 I_{dj}&=\{h<j:b_h^0\le a_j-d\},&
 p_{dj}^u&=\1_{\{b_j^u\le a_j-d\}},\quad u=0,1,\\
 \Delta_{dj}&=P_{I_{dj}\cup\{j\}}-P_{I_{dj}},&
 L_j&=\sum_d w_d(p_{dj}^1-p_{dj}^0)\Delta_{dj}.
\end{aligned}
\end{equation}
Put $SF=(\sum_j|L_jF|^2)^{1/2}$. Condition \eqref{eq:agree} says that
the choice of threshold for $r_h$ cannot affect its membership in
$I_{dj}$ at a later coordinate $j$. At $h=j$ the two choices can
give different answers.

\begin{prop}\label{prop:square}
Let $\kappa=9/256$ and $C_m=\kappa\sqrt{m/2}$. For every integer
$m\ge0$ there are arbitrarily small $b>0$ for which one can choose
$2^m$ equally weighted directions, data satisfying \eqref{eq:agree},
a nonnegative $F$ of mean one and an event $E$ of probability $b$
such that
\begin{equation}\label{eq:induction}
 b S\left(F-\frac{\vartheta}{b}\1_E\right)\ge C_m
       \quad\text{on } E,\qquad 0\le\vartheta\le\tfrac12 .
\end{equation}
\end{prop}

We will apply the proposition with $\vartheta=0$. The whole interval
of parameters is needed because the later copies in the induction
contribute a term depending on success in the current copy.

\subsection{Prepending coordinates and making copies}
Write $d_-=\min\Dir$ and $d_+=\max\Dir$. For a new first coordinate
take $b^1=a-d_+$ and $b^0=a-d_-+1$ to make $p^1-p^0=1$ for every
direction. To make the difference zero take $b^1=b^0=a-d_+$.
In either case choose $a<\min_j a_j$ so small that
$b^0\le\min_j a_j-d_+$. The new coordinate is then retained at
every later difference, and \eqref{eq:agree} still holds. Repeating
the second operation provides an auxiliary event of probability
$2^{-k}$ for any positive integer $k$.

To place independent copies in succession, keep the directions and
weights fixed. Within each copy translate all the $a_j,b_j^0,b_j^1$
by the same integer. Choose each translation so that its $a_j$ are
strictly larger than all preceding ones and
\[
 \max_{\text{earlier copies},h} b_h^0
       \le \min_{\text{current copy},j}a_j-d_+ .
\]
Thus every difference in the current copy retains all the earlier
coordinates. Later copies are integrated out by both conditional
expectations in the difference.

\subsection{Combining two groups}\label{sec:merge}
Take two independent systems with direction sets $\Dir_1,\Dir_2$.
Halve the weights in each group. Leave group one unchanged and
transform group two by
\[
 d'=d+K,\qquad a'_j=a_j+H,\qquad (b_j^u)'=b_j^u+H-K .
\]
Choose the integer $H$ first, requiring both
\begin{equation}\label{eq:H}
 \min_{j\in 2}(a_j+H)>\max_{h\in 1}a_h,\qquad
 \min_{j\in 2}(a_j+H)-\max\Dir_1\ge\max_{h\in 1}b_h^0 .
\end{equation}
Here $j\in i$ means that coordinate $j$ belongs to group $i$.
Write $a^{\rm new}$ for the entire list of new horizontal indices.
Now choose an integer $K$ so large that
\begin{equation}\label{eq:K}
\begin{aligned}
 \min(\Dir_2+K)&>\max\Dir_1,\\
 \max_{h\in 2}(b_h^0+H-K)&\le\min a^{\rm new}-\max\Dir_1,\\
 \min_{h\in 1} b_h^1&>\max a^{\rm new}-\min(\Dir_2+K).
\end{aligned}
\end{equation}
All quantities involving $a^{\rm new}$ are already fixed when $K$
is chosen.

For $h<j$ the following table gives the result of comparing either
threshold at $h$ with the new value of $a_j-d$. A pass means that
the threshold is at most $a_j-d$.
\[
\begin{array}{ccc|l}
 \text{group of }h&\text{group of }j&\text{group of }d&\text{result}\\ \hline
 1&1&1&\text{original test in group one}\\
 1&1&2&\text{both fail by \eqref{eq:K}}\\
 1&2&1&\text{both pass by \eqref{eq:H}}\\
 1&2&2&\text{both fail by \eqref{eq:K}}\\
 2&2&1&\text{both pass by \eqref{eq:K}}\\
 2&2&2&\text{original test in group two}
\end{array}
\]
The third comparison is independent of $K$ and uses the second
inequality in \eqref{eq:H}. This proves \eqref{eq:agree}.

Let $P_{[i]}$ retain just the variables of group $i$ and let
$L_j^{[i]}$ use the original weights of that group. For any $G$,
\begin{equation}\label{eq:merge}
 L_j^{\rm new}G=\tfrac12 L_j^{[i]}(P_{[i]}G)\qquad(j\in i).
\end{equation}
Indeed, on directions of the other group the current thresholds
either both fail (for $j\in1$) or both pass (for $j\in2$), by
\eqref{eq:K}. Their difference is zero. On directions of its own
group a coordinate in group one has no preceding coordinate in
group two, and a coordinate in group two excludes all of group one
by the last inequality in \eqref{eq:K}. Thus in either case we first
integrate out the other group.

\subsection{The first successful copy}
We prove Proposition~\ref{prop:square} by induction. For $m=0$
use a single direction, $F=1$ and an event of arbitrarily small
positive dyadic probability on auxiliary coordinates. This works
because $C_0=0$. Suppose \eqref{eq:induction} holds for $C=C_m$.
Choose an instance with $0<b<1/32$. Place $q$ independent copies
in succession and write $F_\ell,E_\ell$ for the data of copy $\ell$.
Define
\begin{equation}\label{eq:copies}
\begin{aligned}
 A_{\ell-1}&=\bigcap_{k<\ell}E_k^c,\qquad
 E^{(q)}=\bigcup_{\ell=1}^q E_\ell,\qquad B_q=1-(1-b)^q,\\
 F^{(q)}&=\frac b{B_q}\sum_{\ell=1}^q\1_{A_{\ell-1}}F_\ell .
\end{aligned}
\end{equation}
Then $\Prob(E^{(q)})=B_q$ and
$\E F^{(q)}=(b/B_q)\sum_{\ell=1}^q(1-b)^{\ell-1}=1$.

We claim that if $B_q\le1/4$, then
\begin{equation}\label{eq:rep}
 B_q S\left(F^{(q)}-\frac{\eta}{B_q}\1_{E^{(q)}}\right)
       \ge C\quad\text{on }E^{(q)},\qquad 0\le\eta\le\tfrac14 .
\end{equation}
Fix a coordinate $j$ in copy $\ell$. The event $A_{\ell-1}$ is
known to both conditional expectations in every $\Delta_{dj}$.
Work on $A_{\ell-1}$ and put $v_\ell=(1-b)^{q-\ell}$.
After integrating in all later copies, their contribution to
the sum in \eqref{eq:copies} before multiplication by $b/B_q$ is
\[
 \1_{E_\ell^c}\sum_{h=0}^{q-\ell-1}(1-b)^h
     =\1_{E_\ell^c}\frac{1-v_\ell}{b}.
\]
The corresponding expectation of $\1_{E^{(q)}}$ is
$1-v_\ell+v_\ell\1_{E_\ell}$. The terms from earlier copies are
annihilated by the difference. Thus, on $A_{\ell-1}$,
\begin{equation}\label{eq:correction}
 L_j\left(F^{(q)}-\frac{\eta}{B_q}\1_{E^{(q)}}\right)
 =\frac b{B_q}L_j^{(\ell)}
       \left(F_\ell-\frac{1-(1-\eta)v_\ell}{b}\1_{E_\ell}\right),
\end{equation}
where $L_j^{(\ell)}$ acts on copy $\ell$ alone.
Only now do we restrict to $A_{\ell-1}\cap E_\ell$. Since
$v_\ell\ge1-B_q\ge3/4$, the new parameter lies in $[0,7/16]$.
Retain the square terms from copy $\ell$ and apply
\eqref{eq:induction}. The disjoint union of these first success
events is $E^{(q)}$, proving \eqref{eq:rep}.

\subsection{One more square term}
Choose $q_+$ and $q_-$ to be the first indices at which $B_q$
reaches $7/32$ and $3/32$, respectively. Since
$B_{q+1}-B_q\le b<1/32$, we have $q_+>q_-\ge1$ and
\[
 B_+=B_{q_+}\in[7/32,1/4],\qquad
 B_-=B_{q_-}\in[3/32,1/8].
\]
Set $B=(B_++B_-)/2$. Before the $q_+$ copies insert a sign $r$
whose coefficient difference is one in every direction. On the two
branches $r=\pm1$ set, respectively,
\[
 F'=\frac{B_\pm}{B}F^{(q_\pm)},\qquad
 \1_{E'}=\1_{E^{(q_\pm)}} .
\]
The last $q_+-q_-$ copies are unused on the negative branch.
We have $\E F'=1$ and $\Prob(E')=B$. All later differences retain
$r$, so on $E'$ their square sum for $F'-\eta\1_{E'}/B$ is at least
$C^2/B^2$ by \eqref{eq:rep}, for $0\le\eta\le1/4$.
Conditional on $r=\pm1$ the mean of that input is $(1-\eta)B_\pm/B$.
Hence
\[
 B L_r\left(F'-\frac{\eta}{B}\1_{E'}\right)
     =(1-\eta)\frac{B_+-B_-}{2}\,r .
\]
The absolute value on the right is at least
$(3/4)(3/64)=\kappa$. Adding this term in squares gives
\begin{equation}\label{eq:gain}
 B S\left(F'-\frac{\eta}{B}\1_{E'}\right)\ge\sqrt{C^2+\kappa^2}
         \quad\text{on }E',\qquad 0\le\eta\le\tfrac14 .
\end{equation}

\subsection{Restoring the parameter interval}
Make two independent copies of this last system. At the start of
each group prepend auxiliary coordinates with zero coefficient
differences to define an independent event $G_i$ of probability
$g=2^{-k}$. Combine the two groups as in Section~\ref{sec:merge}.
Let
\[
\begin{aligned}
 F_*&=\frac{\1_{G_1}F'_1}{g}\frac{\1_{G_2}F'_2}{g},\\
 E_*&=(G_1\cap E'_1\cap G_2^c)\cup(G_2\cap E'_2\cap G_1^c),\\
 b_*&=2g(1-g)B.
\end{aligned}
\]
Then $\E F_*=1$ and $\Prob(E_*)=b_*$. Integrating in group two gives
\[
 P_{[1]}F_*=\1_{G_1}F'_1/g,\qquad
 P_{[1]}\1_{E_*}=(1-g)\1_{G_1}\1_{E'_1}+gB\1_{G_1^c}.
\]
For an original coordinate $j$ of the first copy the event $G_1$
is known before the difference is taken. On $G_1\cap E'_1\cap G_2^c$,
formula \eqref{eq:merge} therefore gives
\[
 L_j^{\rm new}\left(F_*-\frac{\vartheta}{b_*}\1_{E_*}\right)
   =\frac1{2g} L_j^{[1]}
          \left(F'_1-\frac{\vartheta}{2B}\1_{E'_1}\right).
\]
Here $g(1-g)/b_*=1/(2B)$. On the other part of $E_*$ interchange
the roles of the two groups. For $0\le\vartheta\le1/2$ we have
$\vartheta/2\le1/4$. Keeping only the square terms in the
corresponding copy and using \eqref{eq:gain} yields
\[
 b_* S_{\rm new}\left(F_*-\frac{\vartheta}{b_*}\1_{E_*}\right)
       \ge(1-g)\sqrt{C_m^2+\kappa^2}\quad\text{on }E_* .
\]
For $g\le1/(2(m+2))$ one has
$(1-g)^2(m+2)\ge(1-2g)(m+2)\ge m+1$. Thus the right hand side is
at least $C_{m+1}$. There are twice as many directions, still of
equal weight, and $b_*$ can be made arbitrarily small by increasing
$k$. This proves Proposition~\ref{prop:square}.\hfill\qedsymbol

\section{From the square function to torus multipliers}\label{sec:tor}

Realize the signs on $\T^\nu$ by $r_j=r(z_j)$, where
$r(t)=\sgn\sin(2\pi t)$ with arbitrary signs at its zeros. Denote the
lift of $F$ by $\widetilde F(z)=F(r_1,\ldots,r_\nu)$. Let $\proj_I$
be conditional expectation given the full circle coordinates
$(z_j)_{j\in I}$. Integration in the other coordinates gives
\begin{equation}\label{eq:lift}
 \proj_I\widetilde F=\widetilde{P_I F},\qquad
 \proj_I e_k=\1_{\{\supp k\subseteq I\}} e_k,\qquad
 e_k(z)=\exp(2\pi\ii k\cdot z),
\end{equation}
where $\supp k=\{j:k_j\ne0\}$. Write $\widetilde\Delta_{dj}$ and
$\widetilde L_j$ for the operators in \eqref{eq:square} with $\proj_I$
in place of $P_I$.

Let $H_j^{\even}$ be the identity and let $H_j^{\odd}$ be the Hilbert
transform in the $j$th circle variable. Their symbols are
$h_{\even}(t)=1$ and $h_{\odd}(t)=-\ii\sgn t$, where $\sgn 0=0$.
For $s\in\{\even,\odd\}$ and $\omega\in\{0,1\}^\nu$ define
\[
 U_\omega^s=\sum_{j,d}w_d p_{dj}^{\omega_j}H_j^s\widetilde\Delta_{dj}.
\]
Its multiplier vanishes at zero. For $k\ne0$ let $j=\max\supp k$.
Then its symbol is
\begin{equation}\label{eq:symbol}
 u_\omega^s(k)=h_s(k_j)\sum_d w_d
        \1_{\{\max_{\ell\in\supp k} b_\ell^{\omega_\ell}\le a_j-d\}} .
\end{equation}
Indeed, $\widetilde\Delta_{dh}$ retains $e_k$ precisely when
$k_h\ne0$ and $\supp k\setminus\{h\}\subseteq I_{dh}$. This forces
$h=j$. For $\ell<j$ condition \eqref{eq:agree} permits the use of
$b_\ell^{\omega_\ell}$ instead of $b_\ell^0$. The current coefficient
$p_{dj}^{\omega_j}$ supplies the last test. By Parseval's identity,
$\|U_\omega^s\|_{2\to2}\le1$. The difference operators are unchanged
under the complementary choice $1-\omega$, whence
\begin{equation}\label{eq:diff}
 U_\omega^s-U_{1-\omega}^s=
       \sum_j(2\omega_j-1)H_j^s\widetilde L_j .
\end{equation}

\begin{lemma}\label{lem:tor}
There are absolute constants $c,c'>0$ such that, for the data in
Proposition~\ref{prop:square} with $m\ge1$ and for either $s$, one
can choose $\omega$ and a nonnegative trigonometric polynomial $P$
of integral one satisfying
\begin{equation}\label{eq:tor}
 \meas\{z:|U_\omega^s P(z)|>c C_m/b\}\ge c'b .
\end{equation}
\end{lemma}

\begin{proof}
For fixed values of the signs in $I_{dj}$ let $v_\pm$ be the two
conditional means of $F$ obtained by also fixing $r_j=\pm1$.
Then $\Delta_{dj}F=r_j(v_+-v_-)/2$. It follows that
$L_jF=r_j B_j$, where $B_j$ is real and depends only on signs with
index below $j$. In particular $\sum_j B_j^2=(SF)^2$.
Using the same notation for the lifted $B_j$, we get
\[
 H_j^s\widetilde L_j\widetilde F=q_s(z_j)B_j,\qquad
 q_{\even}=r,\qquad q_{\odd}=\mathcal H r ,
\]
where $\mathcal H$ is the circle Hilbert transform. Both $q_s$ are
real and satisfy $q_s(t+1/2)=-q_s(t)$ almost everywhere. For the
odd case use the conjugate symmetry of the symbol and commutation
with translations. The sign function has mean zero, so Parseval's
identity gives $\|q_s\|_2=1$ in both cases. Thus the absolute constant
\[
 p=\min_s|\{t\in\T:|q_s(t)|\ge1/2\}|
\]
is positive. The half-period symmetry gives the same lower bound
after conditioning on either value of $r(t)$.

Condition now on the full sign vector $\mathbf r$, which fixes all
the $B_j$. Put
\[
 V=\sum_j B_j^2,\qquad
 X=\sum_j B_j^2\1_{\{|q_s(z_j)|\ge1/2\}}.
\]
Given $\mathbf r$, each circle coordinate is uniform on the
corresponding half-circle. Thus $0\le X\le V$ and
$\E(X\mid\mathbf r)\ge pV$. For $V>0$ we obtain
$\Prob(X\ge pV/2\mid\mathbf r)\ge p/2$ by bounding $X$ separately
on this event and its complement. On the lift of $E$ we have
$V\ge C_m^2/b^2$ by \eqref{eq:induction} with $\vartheta=0$.
Consequently on a set of measure at least $pb/2$,
\[
 V_z:=\sum_j |q_s(z_j)B_j|^2\ge X/4\ge p C_m^2/(8b^2).
\]

Independently choose the $\omega_j$ uniformly in $\{0,1\}$ and let
$Y=\sum_j(2\omega_j-1)q_s(z_j)B_j$. For fixed $z$ we have
$\E_\omega Y^2=V_z$ and $\E_\omega Y^4\le3V_z^2$, since only terms
in which every sign occurs an even number of times survive.
When $V_z>0$,
\[
 V_z/2\le\E_\omega(Y^2\1_{\{Y^2>V_z/2\}})
 \le(\E_\omega Y^4)^{1/2}\Prob_\omega(Y^2>V_z/2)^{1/2}.
\]
The probability is at least $1/12$. Integrating in $z$ and using
\eqref{eq:diff}, we can fix $\omega$ with
\[
 \meas\{|(U_\omega^s-U_{1-\omega}^s)\widetilde F|
                   >\sqrt p\, C_m/(4b)\}\ge pb/24 .
\]
One of the two choices has modulus greater than $\sqrt p\,C_m/(8b)$
on a set of measure at least $pb/48$. Denote that choice by $\omega$.

Take $c=\sqrt p/16$. Convolve $\widetilde F$ with a product of
one-dimensional Fej\'er kernels of sufficiently high order to obtain
$P$. The kernels are nonnegative approximate identities of mass one,
and $\widetilde F\in L^2$ since it takes only finitely many values.
The $L^2$ contraction already proved gives
\[
 \meas\{|U_\omega^s(P-\widetilde F)|>c C_m/b\}
 \le\frac{b^2}{c^2 C_m^2}\|P-\widetilde F\|_2^2<pb/96 .
\]
This proves \eqref{eq:tor} with $c'=p/96$.
\end{proof}

\section{Realization by homogeneous singular integrals}\label{sec:euclid}

\subsection{Choosing the frequencies}
Fix $m\ge1$. In Proposition~\ref{prop:square} take $b$ so small that
\begin{equation}\label{eq:bsmall}
 \lambda_s:=\frac{\gamma_s c C_m}{2b}>\log(4\sqrt n)+1
                       \qquad(s=\even,\odd),
\end{equation}
where $c$ is the absolute constant in Lemma~\ref{lem:tor}. Add the
same integer to all $d$ and subtract it from all $b_j^u$ to ensure
$d\ge1$. Then add a common integer to all $a_j,b_j^u$ so that
$b_j^u\ge1$ and $a_j-\max\Dir\ge1$. Neither translation changes any
comparison in \eqref{eq:agree} or \eqref{eq:square}.

For each $s$ choose $\omega,P$ as in Lemma~\ref{lem:tor}.
We suppress the dependence on $s$. Put $K=\nu+1$. For $D>1$ set
\begin{equation}\label{eq:geometry}
 \delta_d=D^{-Kd},\quad
 W_D=\sum_{d\in\Dir}w_d A_{\delta_d},\quad
 \zeta_j=D^{Ka_j}\ev1+D^{Kb_j^{\omega_j}-j}\ev n .
\end{equation}
For $k\ne0$ and $j=\max\supp k$ the projection in direction
$\Theta_{\delta_d}(u)$ is
\begin{equation}\label{eq:projection}
 \zeta(k)\cdot\Theta_{\delta_d}(u)
   =\frac{u_1\sum_\ell k_\ell D^{K(a_\ell-d)}
          +\sum_\ell k_\ell D^{Kb_\ell^{\omega_\ell}-\ell}}
          {\sqrt{1+\delta_d^2|u|^2}} .
\end{equation}
Since the $a_\ell$ are strictly increasing, the largest horizontal
exponent $K(a_j-d)$ occurs only at $\ell=j$. The vertical exponents
have distinct nonzero residues $K-\ell$ modulo $K$. If
\begin{equation}\label{eq:horizontal}
 \max_{\ell\in\supp k}b_\ell^{\omega_\ell}\le a_j-d,
\end{equation}
every vertical exponent with $k_\ell\ne0$ is at most $K(a_j-d)-1$.
Otherwise some vertical exponent is at least
$K(a_j-d)+K-\ell>K(a_j-d)$.

Write $M=M(k,d)$ for the largest exponent occurring with nonzero
coefficient. We have $M\ge1$. After division by $D^M$ the expression
in \eqref{eq:projection} tends uniformly on $\supp\rho$ to $k_j u_1$
in case \eqref{eq:horizontal} and to a constant $k_\ell\ne0$
otherwise. Both limits are bounded away from zero since $|u_1|>1$
on $\supp\rho$. Put $\Psi_D=(W_D)_s$ and
$\Lambda=\{k\ne0:\widehat P(k)\ne0\}$. This set is nonempty by
\eqref{eq:tor}. The finiteness of $\Lambda$ and $\Dir$, and the
invariance of the absolute projection under reflection, imply
\begin{equation}\label{eq:growth}
 \min_{k\in\Lambda,\ \theta\in\supp\Psi_D}
             |\zeta(k)\cdot\theta|\longrightarrow\infty .
\end{equation}

\subsection{The annular limit}
Let $\Psi\in L^1(\Sphere)$ have mean zero, and fix $\xi$ with
$\inf_{\theta\in\supp\Psi}|\xi\cdot\theta|>0$. Then
\begin{equation}\label{eq:mult}
\begin{aligned}
 m_\Psi(\xi)
 &=\lim_{\eps\downarrow0,\,A\to\infty}
      \int_{\eps<|y|<A}\frac{\Psi(\widehat y)}{|y|^n}
                             \exp(-2\pi\ii \xi\cdot y)\,\dd y\\
 &=\int_{\Sphere}\Psi(\theta)
       \left(-\log|\xi\cdot\theta|-\frac{\pi\ii}{2}
                    \sgn(\xi\cdot\theta)\right)\dd\sigma(\theta).
\end{aligned}
\end{equation}
For completeness, subtract $\cos(2\pi t)$ in the cosine term on
each sphere of radius $t$ in the finite annulus. For
$a=\xi\cdot\theta$ and $\eta>0$ we have
\[
\begin{aligned}
 \int_0^\infty \mathrm e^{-\eta t}
   \frac{\cos(2\pi at)-\cos(2\pi t)}t\,\dd t
   &=\tfrac12\log\frac{\eta^2+4\pi^2}{\eta^2+4\pi^2a^2},\\
 \int_0^\infty \mathrm e^{-\eta t}
   \frac{\sin(2\pi at)}t\,\dd t&=\arctan(2\pi a/\eta).
\end{aligned}
\]
Differentiate in $a$ and determine the integration constants at
$a=1$ and $a=0$, respectively. Near zero the two integrands are
bounded in modulus by $C(1+a^2)t$ and $2\pi|a|$. Integration by
parts with the decreasing amplitude $\mathrm e^{-\eta t}/t$ bounds
the tails from $A$ to infinity by $C(1+|a|^{-1})/A$ uniformly in
$\eta\ge0$. At the fixed frequency under consideration $|a|$ is
bounded above and away from zero on the angular support. We may
therefore let $\eta\downarrow0$ to obtain the ordinary improper
integrals and take the annular limit under the angular integral.

For each sufficiently large fixed $D$ use \eqref{eq:mult} with
$\Psi_D$ and $\xi=\zeta(k)$, $k\in\Lambda$. Only the logarithm
survives for the even projection and only the sign for the odd
projection. In each case the surviving factor has the parity of
the projection, so its integral against $\Psi_D$ equals its integral
against $W_D$.

We now let $D\to\infty$. In the logarithm for a fixed $d$ the term
$M(k,d)\log D$ integrates to zero since $\int\rho=0$. Uniform
convergence after division by $D^{M(k,d)}$ gives, in the horizontal
case, the two limits
\[
\begin{aligned}
 -\int\rho(u)\log|k_j u_1|\,\dd u&=\gamma_{\even},\\
 -\frac{\pi\ii}{2}\int\rho(u)\sgn(k_j u_1)\,\dd u
                  &=-\ii\gamma_{\odd}\sgn k_j .
\end{aligned}
\]
In the vertical case both limits are constants times $\int\rho$,
hence zero. By \eqref{eq:symbol} we obtain
\begin{equation}\label{eq:limit}
 m_{\Psi_D}(\zeta(k))\longrightarrow
       \gamma_s u_\omega^s(k)\qquad(k\in\Lambda).
\end{equation}

\newpage
\subsection{Compactly supported tests}
Use \eqref{eq:phase} with the vectors in \eqref{eq:geometry} and
write $Z_D$ for $Z$. For $x\in Q$ one has $\chi(x-t\theta)=1$
when $0<t\le1$ and $\chi(x-t\theta)=0$ when $t>4\sqrt n$.
For each nonzero frequency the difference between the cutoff wave
and the full plane wave has radial amplitude, after extracting its
phase,
\[
 A_{x,\theta}(t)=\frac{\chi(x-t\theta)-1}{t},\qquad t\ge1.
\]
The amplitude vanishes at $1$ and tends to zero at infinity. Moreover,
\[
 \int_1^\infty |A_{x,\theta}'(t)|\,\dd t
 \le \int_1^\infty\frac{\dd t}{t^2}
       +\|\nabla\chi\|_\infty\int_1^{4\sqrt n}\frac{\dd t}{t}
 =1+\|\nabla\chi\|_\infty\log(4\sqrt n).
\]
Integration by parts gives
\[
 \left|\int_1^\infty A_{x,\theta}(t)
      \exp(-2\pi\ii t\zeta(k)\cdot\theta)\,\dd t\right|
 \le\frac{1+\|\nabla\chi\|_\infty\log(4\sqrt n)}
          {2\pi|\zeta(k)\cdot\theta|}.
\]
By \eqref{eq:growth} and $\|\Psi_D\|_1\le1$ the sum of these errors
weighted by the fixed Fourier coefficients of $P$ tends uniformly
to zero. The constant Fourier coefficient equals one and contributes
$T_{\Psi_D}\chi(x)$. Its integral over $t\le1$ is zero by cancellation,
so its absolute value is at most $\log(4\sqrt n)$. Using
\eqref{eq:limit} we arrive at
\[
 \sup_{x\in Q,\ z\in\T^\nu}
 \left|T_{\Psi_D} f_z(x)-\gamma_s U_\omega^s P(z+Z_D(x))\right|
 \le \log(4\sqrt n)+o(1).
\]
By \eqref{eq:bsmall}, \eqref{eq:tor} and translation invariance of
$\meas$, for sufficiently large $D$ and every $x\in Q$ we have
$\meas\{z:|T_{\Psi_D} f_z(x)|>\lambda_s\}\ge c'b$. Thus
\begin{equation}\label{eq:finalratio}
 \WT(\Psi_D)\ge
       \frac{\gamma_s c c' |Q|}{4\int\chi}\, C_m\ge c_n\sqrt m
\end{equation}
by \eqref{eq:phasebound}. The choices of $\omega$ and $P$ may depend
on the parity, but $W_D$ does not. Choose $D$ large enough for both
estimates and then choose the two phases separately. Consecutive
scales in decreasing order have ratio at least $D^K$. Taking
$D^K>\max(3,L)$ and $D^{-K}<a$ gives all the separation and size
conditions by \eqref{eq:ring}. This proves Theorem~\ref{thm:finite}.
\hfill\qedsymbol

\section{A single angular function}\label{sec:fixed}

\subsection{Choosing successive blocks}
Choose an open cap $U$ centered at $v$ with $\overline U\subset V$
and $\overline U\cap(-\overline U)=\varnothing$. Rotate the profile
to $v$. Alternate the two parities, writing $s_j=\even$ for odd $j$
and $s_j=\odd$ for even $j$. Start with $\epsilon_1=1$. At step $j$
we are given $\epsilon_j>0$ and
$\Gamma_{<j}=\sum_{i<j}c_i W_i$.

Choose a cap $V_j$ centered at $v$, compactly contained in $U$,
of radius less than $2^{-j}$, disjoint from all previous supports,
and satisfying
\begin{equation}\label{eq:smallcap}
 \sigma(V_j)\le\epsilon_j\exp(-1/\epsilon_j).
\end{equation}
By \eqref{eq:ring} all earlier supports stay a positive distance from
$v$. Apply Theorem~\ref{thm:finite} with $c_n\sqrt m>16j/\epsilon_j$
and scales small enough that $\supp W_j\Subset V_j$. We obtain
$\|W_j\|_1=1$, $\|W_j\|_{H^1}\le C_n$, a nonzero nonnegative
$u_j\in C_c^\infty(\R^n)$, a number $\tau_j>0$ and a bounded Borel
set $B_j$ with
\begin{equation}\label{eq:block}
 |T_{(W_j)_{s_j}}u_j|>\tau_j\ \text{on }B_j,\qquad
 \tau_j|B_j|>\frac{16j}{\epsilon_j}\|u_j\|_1 .
\end{equation}
The strict bound allows us to cut the superlevel set down to a large cube.

For $c_j=\epsilon_j$ and $2\epsilon_j$, the two values of
$T_{(\Gamma_{<j}+c_jW_j)_{s_j}}u_j$ are separated by more than $\epsilon_j\tau_j$ on $B_j$, by \eqref{eq:block}.
Thus one choice gives
\[
 |T_{(\Gamma_{<j}+c_j W_j)_{s_j}}u_j|>\epsilon_j\tau_j/2
\]
on a subset of $B_j$ of measure at least $|B_j|/2$. Fix that
choice. Only then choose $\epsilon_{j+1}$ so that
\begin{equation}\label{eq:tail}
 0<\epsilon_{j+1}\le\epsilon_j/2,\qquad
 4\epsilon_{j+1}L_{u_j}<\epsilon_j\tau_j/4 .
\end{equation}

\subsection{The limit and its projections}
The atomic expansions of the blocks in $\Gamma=\sum_j c_jW_j$
have total coefficient mass at most $C_n\sum_j c_j\le4C_n$, so
$\Gamma\in\Hzero$. By disjointness and geometric decay,
\[
 |\Gamma|=\sum_j c_j|W_j|,\qquad
 1\le\|\Gamma\|_1=\sum_j c_j\le4,\qquad
 \left\|\sum_{i>j}c_iW_i\right\|_1\le4\epsilon_{j+1}.
\]
The sum is locally finite away from $v$. Both parity projections
are $L^1$ contractions, so by \eqref{eq:stable} and \eqref{eq:tail}
the remaining terms change the projected principal value on $u_j$
by less than $\epsilon_j\tau_j/4$ everywhere. Consequently
\[
 \WT(\Gamma_{s_j})
      \ge\frac{\epsilon_j\tau_j |B_j|}{8\|u_j\|_1}>2j .
\]
Both parities occur infinitely often. For
$\Phi=\Gamma/\|\Gamma\|_1$ we conclude that
\begin{equation}\label{eq:fixed}
 \WT(\Phi_{\even})=\WT(\Phi_{\odd})=\infty .
\end{equation}

For $\varphi(t)=t\log^+t$, with $\varphi(0)=0$, Jensen's inequality
on $V_j$ and \eqref{eq:smallcap} yield
\[
 \int_{\Sphere}\varphi(|c_jW_j|)\,\dd\sigma
 \ge\sigma(V_j)\varphi\!\left(\frac{c_j}{\sigma(V_j)}\right)
 \ge c_j\log\frac{c_j}{\sigma(V_j)}\ge1 .
\]
The caps can be nested, but the actual supports are disjoint, so the
integrals on the left sum to $\int\varphi(|\Gamma|)\,\dd\sigma$.
This proves $\Gamma\notin L\log L$. The same holds for $\Phi$ since
$|\log^+(at)-\log^+t|\le|\log a|$ for $a,t>0$ and $\Gamma\in L^1$.

\subsection{All linear combinations}
Reflection $\mathsf R f(x)=f(-x)$ preserves our test class and
$T_{J\Psi}=\mathsf R T_\Psi\mathsf R$ by substitution. Hence
$\WT(J\Psi)=\WT(\Psi)$. If $\WT(\Omega)<\infty$ for
$\Omega=\alpha\Phi+\beta J\Phi$, then $\weak{g+h}\le2(\weak g+\weak h)$
gives finite weak bounds for both projections. Yet
\[
 \Omega_{\even}=(\alpha+\beta)\Phi_{\even},\qquad
 \Omega_{\odd}=(\alpha-\beta)\Phi_{\odd}.
\]
At least one coefficient is nonzero, contradicting \eqref{eq:fixed}.
The pointwise inequality $|T_\Omega f|\le T_\Omega^*f$ on smooth
inputs completes the proof of Theorem~\ref{thm:main}(i).

\clearpage
\section{Common tests and divergence along fixed radii}\label{sec:div}

In this section we need only $\Omega\in L^1(\Sphere)$,
$\int\Omega\,\dd\sigma=0$ and $\WT(\Omega)=\infty$.

\begin{lemma}\label{lem:small}
Given $A,M,\eta,\delta,r_0>0$, there exist a nonnegative
$v\in C_c^\infty(\R^n)$ supported in $Q_{A+2}$, a dyadic number
$0<r<r_0$ and a Borel set $G\subset Q_A$ such that
\begin{equation}\label{eq:small}
 \|v\|_1<\eta,\quad |Q_A\setminus G|<\delta,\quad
 |T_{\Omega,R}v(x)|>M\quad(x\in G,\ 0\le R\le r).
\end{equation}
Here $R=0$ denotes the principal value.
\end{lemma}

\begin{proof}
Set $D=Q_{A+1}$. Choose $K,H>0$ with
$|Q_A|(\mathrm e^{-K}+4M/H)<\delta$.
By \eqref{eq:weak} we can find a nonnegative smooth test and a
positive level for which the weak ratio exceeds $H(K+1)|D|/\eta$.
Restrict the superlevel set to a bounded subset of positive measure
while keeping this strict inequality. Multiply the function by a
positive constant to bring the level to $H$. For $u_a(x)=u(x/a)$
a change of variables in \eqref{eq:trunc} gives
\[
 T_{\Omega,aR}u_a(ax)=T_{\Omega,R}u(x)\quad(R\ge0).
\]
The $L^1$ norm and the measure of the test set are both multiplied
by $a^n$. Choosing $a$ sufficiently small and relabeling, we obtain
$u\ge0$ supported in $Q$ and a Borel set $F\subset Q$ such that
\[
 |T_\Omega u|>H\ \text{on }F,\qquad
 0<\|u\|_1<\frac{\eta |F|}{(K+1)|D|}.
\]

Let $N=\lceil K|D|/|F|\rceil$. Take independent centers $Y_i$ uniform
on $D$ and independent coefficients $c_i$ uniform on $[0,1]$,
independent also of the centers. Put
\[
 v=\sum_{i=1}^N c_i u(\,\cdot-Y_i).
\]
For every choice of centers and coefficients the support lies in
$Q_{A+2}$ and $\|v\|_1\le N\|u\|_1<\eta$, since $|F|\le|D|$.

Fix $x\in Q_A$. As $x-F\subset D$, the probability that no translate
$Y_i+F$ contains $x$ is at most $(1-|F|/|D|)^N\le\mathrm e^{-K}$.
If some translate contains $x$, choose the first such $i$ using only
the centers. With all centers and all other coefficients fixed we have
$T_\Omega v(x)=B+c_i a$, where $|a|>H$. The set of $c_i$ for which
$|B+c_i a|\le2M$ has diameter at most $4M/H$. Its conditional
probability is therefore at most $4M/H$. The first index is a
measurable choice and $T_\Omega u$ is continuous by \eqref{eq:stable}.
Tonelli's theorem now gives
\[
 \E|\{x\in Q_A:|T_\Omega v(x)|\le2M\}|
       \le |Q_A|(\mathrm e^{-K}+4M/H)<\delta .
\]
Fix a realization with exceptional measure less than $\delta$ and
set $G=\{x\in Q_A:|T_\Omega v(x)|>2M\}$. After fixing $v$, choose
a dyadic $0<r<r_0$ with $r\|\Omega\|_1\|\nabla v\|_\infty<M$.
By \eqref{eq:stable} the error from truncation is less than $M$
simultaneously for every $0<R\le r$. The set $G$ is independent of
$R$, as required.
\end{proof}

\begin{proof}[Proof of Theorem~\ref{thm:main}(ii)]
Apply Lemma~\ref{lem:small} with $A=M=1$ and
$\eta=\delta=r_0=2^{-j}$. Put $E_j=G\cap[0,1]^n$ and $\rho_j=r$.
Then $|E_j|>1-2^{-j}$, so $v$ is nonzero. The function
$f_j=v/\|v\|_1$ has the required support and gives a lower bound
strictly greater than $2^j$ for the principal value and every
truncation with $0<R\le\rho_j$ on $E_j$.
\end{proof}

\begin{proof}[Proof of Theorem~\ref{thm:main}(iii)]
Set $\eta_1=r_0=1$. At the $j$th step let
\[
 g_{j-1}=\sum_{i<j}v_i,\qquad M_j=2^j+1+\|\Omega\|_1 L_{g_{j-1}} .
\]
Apply Lemma~\ref{lem:small} with $A=j$, $M=M_j$, $\eta=\eta_j$,
$\delta=2^{-j}$ and radius bound $r_{j-1}/2$. We obtain $v_j\ge0$
and a dyadic $r_j<r_{j-1}/2$ with
\[
 \|v_j\|_1<\eta_j,\qquad
 |\{x\in Q_j:|T_{\Omega,r_j}v_j(x)|\le M_j\}|<2^{-j}.
\]
Choose the next mass bound only after $r_j$ is fixed, taking
\[
 0<\eta_{j+1}\le
 \min\left\{\frac{\eta_j}{2},
            \frac{2^{-j} r_j}{4\sqrt n\,j\|\Omega\|_1}\right\}.
\]
Here $\|\Omega\|_1>0$ since $\WT(\Omega)=\infty$.

Let $f=\sum_j v_j$ and $h_j=\sum_{i>j}v_i$. Then $f\ge0$,
$\|f\|_1\le2$ and $\|h_j\|_1\le2\eta_{j+1}$. Estimate \eqref{eq:local}
implies
\[
 \int_{Q_j}|T_{\Omega,r_j}h_j|
   \le\frac{2\sqrt n\,j}{r_j}\|\Omega\|_1\,2\eta_{j+1}\le2^{-j}.
\]
Thus in $Q_j$ the tail has absolute value greater than one on a set
of measure at most $2^{-j}$. Take a common full measure domain for
the truncations of these countably many inputs. Outside the two
exceptional sets in $Q_j$, linearity and \eqref{eq:stable} give
\[
\begin{aligned}
 |T_{\Omega,r_j}f|
 &\ge |T_{\Omega,r_j}v_j|-|T_{\Omega,r_j}g_{j-1}|-|T_{\Omega,r_j}h_j|\\
 &> M_j-\|\Omega\|_1 L_{g_{j-1}}-1=2^j.
\end{aligned}
\]
The exceptional measures are summable and $Q_j\uparrow\R^n$.
Almost every point therefore satisfies this inequality for all
sufficiently large $j$. This proves \eqref{eq:div}.
\end{proof}

\section{Odd kernels with separated signs}\label{sec:separation}

The odd part $\Phi_{\odd}$ in Theorem~\ref{thm:main} belongs to
$\Hzero$. We now require the positive and negative parts to be
supported in disjoint closed caps. By the next estimate and the
$L\log L$ results of Seeger \cite{Seeger} and Lai \cite{Lai}, a
mean-zero counterexample with this property must lie outside $H^1$.

\begin{prop}\label{prop:separation}
Let $0\ne F\in\Hzero$ and set $A=\|F\|_1/\sigma(\Sphere)$.
Suppose that $\psi$ is Lipschitz with constant $L$, that $|\psi|\le1$
and that $\operatorname{Re}(\psi F)\ge c|F|$ almost everywhere for
some $c>0$. With $\log^+0=0$, we have
\begin{equation}\label{eq:separation}
 c\int_{\Sphere}|F|\log^+\!\left(\frac{|F|}{A}\right)\dd\sigma
 \le C_n\bigl(1+\log(1+L)\bigr)\|F\|_{H^1}.
\end{equation}
In particular, a real $F\in\Hzero$ whose positive and negative
parts have disjoint closed supports belongs to $L\log L(\Sphere)$.
\end{prop}

\newpage
\begin{proof}
Let $\mathcal M$ be the centered Hardy--Littlewood maximal operator
on the sphere, with the whole sphere allowed as a ball. Write
$g=|F|/A$, $u=\log\mathcal Mg$ and $u_k=\min(u,k)$ for $k\ge1$.
The average of $g$ is one, so $u\ge0$. The weak type $(1,1)$
estimate for $\mathcal M$ gives
$\sigma\{u>t\}\le C_n\mathrm e^{-t}$ for $t\ge0$. Indeed, from
the balls with average above a given level one can select a
disjoint subfamily whose fivefold dilates cover the level set,
and $\sigma$ is doubling.

For a ball $B=B(x_B,r)$ write $\langle w\rangle_B$ for the average
of $w$ over $B$. We take $0<r\le\pi$, and interpret any radius at least $\pi$
as giving the whole sphere. Integration of the distribution function gives
\[
 \langle u_k\rangle_B
 \le\int_0^\infty\min\{1,C_n\mathrm e^{-t}/\sigma(B)\}\,\dd t
 \le C_n(1+\log^+(1/r)),
\]
since $\sigma(B)$ is comparable to $r^{n-1}$. Put
$m_B=\operatorname*{ess\,inf}_{B}\mathcal Mg$ and
$b_B=\min(k,\log m_B)$. Then $1\le m_B<\infty$ and
$0\le b_B\le u_k$ almost everywhere on $B$.

For $x\in B$, averages over radii less than $r$ are bounded by
$\mathcal M(g\1_{2B})(x)$. For $s\ge r$ and $z\in B$ we have
$B(x,s)\subset B(z,3s)$, so the average over $B(x,s)$ is at most
$C_n m_B$ by doubling. Likewise
$\int_{2B}g\,\dd\sigma\le C_n\sigma(B)m_B$. Thus for
$t>\log C_n$ the weak type estimate gives
\[
 \sigma\{x\in B:u(x)>\log m_B+t\}
 \le \sigma\{\mathcal M(g\1_{2B})>m_B\mathrm e^t\}
 \le C_n\sigma(B)\mathrm e^{-t}.
\]
Integration yields $\langle u_k-b_B\rangle_B\le C_n$. It follows that
\[
 \langle|\psi u_k-\psi(x_B)b_B|\rangle_B
 \le C_n+\min(2,Lr)b_B
 \le C_n\bigl(1+\log(1+L)\bigr).
\]
For the last estimate use $b_B\le\langle u_k\rangle_B$ and split at
$r=(1+L)^{-1}$. For smaller radii put $s=(1+L)r$ and use
$s\log(1/s)\le1/\mathrm e$.

Pairing $\psi u_k$ with an atom supported in $B$, we may subtract
$\psi(x_B)b_B$ by cancellation. The preceding bound is uniform in
$B$ and $k$. Since $\psi u_k$ is bounded, we may pair it term by term
with any atomic expansion of $F$ converging in $L^1$. Taking the
infimum over such expansions gives
\[
 c\int |F|u_k\,\dd\sigma\le\operatorname{Re}\int F\psi u_k\,\dd\sigma
 \le C_n\bigl(1+\log(1+L)\bigr)\|F\|_{H^1}.
\]
By the differentiation theorem $\mathcal Mg\ge g$ almost everywhere. Hence
$u\ge\log^+g$, and monotone convergence proves \eqref{eq:separation}.

For the last assertion we may assume $F\ne0$. Let $P,N$ be the supports of the positive
and negative parts of $F$. By compactness $\delta=\dist(P,N)>0$.
The function $\psi(\theta)=\max\{-1,1-2\dist(\theta,P)/\delta\}$
has Lipschitz constant at most $2/\delta$ and satisfies
$\psi F=|F|$ almost everywhere. Apply \eqref{eq:separation} and use
$\log(\mathrm e+t)\le\log(\mathrm e+A)+\log^+(t/A)$ for $t\ge0$.
\end{proof}

\begin{corollary}\label{cor:odd}
Let $v\in\Sphere$ and let $V$ be an open cap centered at $v$ with
$\overline V\cap(-\overline V)=\varnothing$. There exists a real
odd $\Omega\in L^1(\Sphere)$ of norm one, compactly supported in
$V\cup(-V)$, nonnegative on $V$ and smooth off $\{v,-v\}$, such that
\[
 \Omega\notin H^1(\Sphere),\qquad \Omega\notin L\log L(\Sphere).
\]
For this $\Omega$, assertions \textup{(i)}--\textup{(iii)} of
Theorem~\ref{thm:main} hold.
\end{corollary}

\newpage
\begin{proof}
Take the particular $\Phi$ constructed in Section~\ref{sec:fixed}
for the cap $V$.
Put $h=\Phi_{\odd}$ and
\[
 \Omega_\pm=\tfrac12\bigl(|\Phi|-J|\Phi|\pm h\bigr).
\]
On $V$ these functions equal $|\Phi|/2\pm\Phi/4\ge|\Phi|/4$.
Since $\int_V\Phi\,\dd\sigma=0$ and $\int_V|\Phi|\,\dd\sigma=1$,
oddness gives $\|\Omega_\pm\|_1=1$. The function
$|\rho|=(\rho_++\rho_-)/2$ is smooth. The injective parametrization
in \eqref{eq:profile}, disjoint supports and local finiteness away
from $v$ therefore give smoothness of $|\Phi|$ away from $v$.

The lower bound on $V$ and $\Phi\notin L\log L$ show that neither
$\Omega_+$ nor $\Omega_-$ belongs to $L\log L$. For each kernel
the positive and negative parts are supported in the two disjoint
closed caps. As both kernels have mean zero, Proposition~\ref{prop:separation}
excludes both from $H^1$.

Finally, $\Omega_+-\Omega_-=h$ and $\WT(h)=\infty$ by \eqref{eq:fixed}.
The weak triangle inequality forces $\WT(\Omega)=\infty$ for at least
one choice $\Omega\in\{\Omega_+,\Omega_-\}$. Fix that choice.
The pointwise bound $|T_\Omega f|\le T_\Omega^* f$ on smooth tests
gives the remaining claim in~\textup{(i)}. Section~\ref{sec:div}
applies to this same kernel and proves \textup{(ii)} and~\textup{(iii)}.
\end{proof}

\subsection*{Use of generative AI}
OpenAI's Codex was used in the development of the mathematical
arguments and the preparation of this manuscript. The authors
take full responsibility for the content of this paper.

\bibliographystyle{amsplain}

\end{document}